\documentclass[11pt]{article}
 \usepackage{amsmath}
\usepackage{amsfonts}
\usepackage{amsthm}
\newtheorem{lemma}{Lemma}

\usepackage{fancyhdr}
\usepackage{graphicx}
\usepackage{color}
\usepackage{natbib}

\usepackage[left=2.5cm,right=2.5cm,top=2.5cm,bottom=2.5cm]{geometry}
\usepackage{lmodern}
\usepackage[T1]{fontenc}
\usepackage[utf8]{inputenc}
\usepackage[english]{babel}

\usepackage{amsopn}             
\usepackage{amssymb}            

\DeclareMathOperator{\diag}{diag}

\DeclareMathOperator{\trace}{\mathrm{trace}}

\newcommand{\X}{\textbf{X}}

\newcommand{\U}{\textbf{U}}
\newcommand{\V}{\textbf{V}}
\newcommand{\vv}{\textbf{v}}
\newcommand{\I}{\textbf{I}}
\newcommand{\Stiefel}[2]{\mathrm{St}(#1,#2)}

\begin{document}
\renewcommand{\headrulewidth}{0pt}
\fancyfoot[L]{JdS2026}
\fancyhead[R]{ }


\begin{center}
{\Large
	{\sc Optimal Canonical factorization of multiblock data}
}
\bigskip

 \underline{Jean-Michel Galharret}$^{1}$ \& Stephanie Bougeard $^{2}$ \& Katrijn Van Deun$^{3}$ \& Mohamed Hanafi$^{1}$
\bigskip

{\it
$^{1}$ Oniris, INRAE, StatSC, Nantes, France. \\
$^{2}$ Epidemiology and Welfare, ANSES, Ploufragan, France. \\
$^{3}$ Department of Methodology and Statistics, Tilburg University, Tilburg, The Netherlands.
}
\end{center}
\bigskip


{\bf R\'esum\'e.} .
Il est fréquent d'analyser des jeux de données structurées en blocs de variables. Par exemple, en biologie, les données omiques proviennent souvent de techniques analytiques différentes (protéomique, métabolomique). L’analyse exploratoire de ces données multiblocs poursuit quatre objectifs principaux : réduire la dimensionnalité de manière conjointe, étudier les relations entre les blocs, analyser les associations entre variables, au sein et entre les blocs, capturer les structures communes et spécifiques aux blocs. De nombreuses méthodes multiblocs permettent de répondre à ces questions, mais l'évaluation de la qualité des estimateurs obtenus est peu abordée. Dans ce travail, nous proposons une version optimale de l'une de ces méthodes (Analyse de CO-inertie multiple) et nous les comparons sur des données simulées. Les résultats montrent que cette nouvelle méthode améliore de manière significative les estimations en terme de biais et de précision.  
 
{\bf Mot-cl\'{e}} Méthodes multiblocs, Factorisation canonique, Anaylse de co-inertie multiple. 

\medskip

{\bf Abstract.} It is common to analyze datasets structured into blocks of variables. For example, in biology, omics data often come from different analytical techniques (proteomics, metabolomics). Exploratory analysis of these multiblock data sets has four main objectives: reduce dimensionality jointly, study the relationships between blocks, analyze associations between variables within and between blocks, and capture the  common and specific structures of the blocks. Many multiblock methods can be used to answer these questions, but the quality of the estimators obtained is rarely assessed. In this work, we propose an optimal version of one of these methods (Multiple CO-inertia Analysis) and compare it on simulated data. The results show that this new method significantly improves estimates in terms of bias and precision.  


\bigskip\bigskip



\section{Introduction}

Data sets structured into blocks of variables measured on the same set of observations are frequently encountered in practice. These blocks may consist of quantitative variables originating from distinct measurement sources or correspond to thematic groupings defined by the user. For instance, in omics studies, blocks typically comprise variables derived from different analytical techniques (e.g., proteomics, metabolomics). In psychology, multiblock data structures commonly arise when multiple sets of variables are collected on the same individuals to capture different psychological domains. For example, distinct blocks may include self-report questionnaire scores assessing personality traits, behavioral task performance measures, and neurophysiological indicators such as electroencephalography  features.

The four expected objectives of exploratory multiblock data analysis are: (i) to perform a joint dimensionality reduction, (ii) to examine relationships among blocks, (iii) to investigate associations among variables both within and across blocks, and (iv) to capture within-block variability in order to reveal shared and block-specific structures in a common latent space.  An unified algebraic framework based on factorization strategies, denoted \textit{canonical factorisation}, was proposed by \citet{Bougeard024} for multiblock methods to achieve these objectives. In practice, canonical factorisation provides a structured framework for analysing data variability at multiple levels: differences between and within blocks, differences between observations by projecting them onto a common subspace. It also facilitates the harmonisation of outputs produced by different methods and supports a more objective criterion-based selection among competing approaches. 

This framework is a compass among multiblock models:  Generalized Canonical Correlation Analysis (GCCA, \citealp{Carroll68}) and its popular case MAXVAR \citep{Carroll68}, Hierarchical Principal Component Analysis (HPCA, \citealp{Wold96,Westerhuis98}), Structuration de Tableaux A Tois Indices de la Statistique (Statis, \citealp{Lavit94}), Multiple Factorial Analysis (MFA, \citealp{escofier1994}), Common Components and Specific Weights Analysis (CCWSA, \citealp{Qannari001}), Multiple CO-inertia Analysis (MCOA, \citealp{Chessel96})  fall within this framework. A benchmark of these methods had been done in \citet{Bougeard024}.

Initially, MCOA was proposed as an alternative to generalized canonical analysis, also known as MAXVAR \citep{Carroll68,Horst59}, for correlating multiple data tables. Compared with other generalisations of Hotelling's canonical correlation analysis \citep{Hotelling35}, such as those proposed by \citet{Kettenring71}, MCOA offers three main advantages. Firstly, it is computationally straightforward as it reduces to the diagonalisation of a symmetric matrix, the other approaches typically rely on iterative optimisation procedures. Secondly, MCOA is particularly effective at summarizing results across multiple datasets. Finally, MCOA provides sequential estimation of canonical factorisation under an orthogonality constraint.  In this work, we propose a new method, Optimal Multiple CO-inertia Analysis (OMCOA), which is a simultaneous version of MCOA. We compare this model with the previous one using simulated data whose structure is known.     

\section{Canonical factorisation}

Consider $N$ individuals characterized by $K$ blocks  $(\textbf{X}_1,\ldots,\textbf{X}_K)$ respectively of $p_1,\ldots,p_K$ variables. Let $\textbf{X}=[\textbf{X}_1|\ldots|\textbf{X}_K]\in \mathcal M_{N,P}(\mathbb R)$ ($P=\sum_{k=1}^K p_k$) be the concatenation of these $K$-blocks. Without loss of generality, the blocks are assumed to be column-centered.

The $(K+1)-$blocks $(\textbf{X}_1,\ldots,\textbf{X}_K,\textbf{X})$ can be factorized in dimension $R=rank(\textbf{X})$ as follows  (see \citealp{Bougeard024}, for the demonstration) 
\begin{align}
  \left\{
	\begin{array}{ll}
		&\textbf{X}   = \textbf{U} \Sigma \textbf{P}^\intercal   \\
		&\textbf{X}_k = \textbf{U} \Sigma_k \textbf{V}_k^\intercal \quad \textrm{for} \quad k=(1, \dots, K)   \label{Eqn_Facto} \\	
		&\textrm{with the constraints} \quad \textbf{U}^\intercal \textbf{U}=\textbf{I} \quad \textrm{and} \quad \|\textbf{p}^{(r)}\|=\|\textbf{v}_k^{(r)}\|=1 \quad \textrm{for} \quad r=(1, \dots, R)\ , 
	\end{array}
	\right.
\end{align}
where
\begin{itemize}
	\item $\textbf{U}\in \mathcal M_{N,R}(\mathbb R)$ is the standardized and orthogonal common components,
	\item $\textbf{P} \in \mathcal M_{P,R}(\mathbb R)$ is the standardized (not necessarily orthogonal) common loadings,
	\item $\textbf{V}_k \in \mathcal M_{p_k,R}(\mathbb R)$ the standardized block-loadings, $\Sigma\in \mathcal M_{R,R}(\mathbb R)$
	\item $\Sigma_k\in \mathcal M_{R,R}(\mathbb R)$ the diagonal scaling matrices with property $\Sigma^2 = \sum_{k=1}^K \Sigma_k^2$ that relate common and block-analyses.
\end{itemize}

\noindent This factorization is \textit{the canonical factorization}. Each multiblock method derives a common component $\textbf{U}$ using a different optimization criterion. Projecting the data onto these common components enables their canonical factorization (for details see \citealp{Bougeard024}). The benchmark in \citet{Bougeard024} showed that all the methods under study produced similar results. However, only the MCOA method guarantees uniqueness of the parameters (due to the orthoganlity constraint), and the proportion of variance it explains can be lower than that of the other methods. To ensure uniqueness of the solution and to obtain an optimal fit, we propose a simultaneous version of MCOA.
 


\section{Multiple CO-Inertia Analysis}
\citet{Chessel96} proposed a sequential algorithm for MCOA, in which the dimensions are computed one at a time. At step $r$, the common component $\mathbf u^{(r)}$ and the block loadings $\vv_k^{(r)}$ maximize
\begin{equation}
	\sum_k w_k\,(\mathbf u^\intercal\X_k^{(r)}\vv_k)^2 \ \text{, under the constraints } \|\mathbf u\|=\|\vv_k\|=1, \label{crit_mcoa}
\end{equation}
where $\X_k^{(1)}=\X_k$ and $w_k>0$ are block weights chosen beforehand. For a given $\mathbf u$, the optimal loadings are $\vv_k=\X_k^{(r)\intercal}\mathbf u/\|\X_k^{(r)\intercal}\mathbf u\|$, so that $\mathbf u^{(r)}$ maximizes $\sum_k w_k\|\X_k^{(r)\intercal}\mathbf u\|^2$: it is the first left singular vector of the weighted concatenated matrix $[\sqrt{w_1}\,\X_1^{(r)}|\cdots|\sqrt{w_K}\,\X_K^{(r)}]$, and the block weights are $\sigma_k^{(r)}=\|\X_k^{(r)\intercal}\mathbf u^{(r)}\|$. Each block is then deflated with respect to its loading, $\X_k^{(r+1)}=\X_k^{(r)}(\I_{p_k}-\vv_k^{(r)}\vv_k^{(r)\intercal})$, which makes the block loadings orthonormal. Since $\mathbf u^{(r)\intercal}\X_k^{(r+1)}=0$ for all $k$, the common components are orthonormal as well. Each step is optimal given the previous ones, but the $R$ dimensions are not fitted simultaneously, and the block weights are computed on the deflated blocks.

Summing \eqref{crit_mcoa} over the dimensions gives the criterion $\sum_{r=1}^R\sum_k w_k(\mathbf u^{(r)\intercal}\X_k\vv_k^{(r)})^2$, to be maximized under $\U\in\Stiefel{N}{R}$ and $\V_k\in\Stiefel{p_k}{R}$, where $\Stiefel{n}{R}=\{\textbf{M}\in\mathcal M_{n,R}(\mathbb R):\textbf{M}^\intercal\textbf{M}=\I_R\}$. Since $\|\X_k-\U\Sigma_k\V_k^\intercal\|^2=\|\X_k\|^2-2\sum_r\sigma_k^{(r)}\mathbf u^{(r)\intercal}\X_k\vv_k^{(r)}+\sum_r(\sigma_k^{(r)})^2$, whose minimum over $\sigma_k^{(r)}$ is $\|\X_k\|^2-\sum_r(\mathbf u^{(r)\intercal}\X_k\vv_k^{(r)})^2$, this is equivalent, for $w_k=1$ (or for the weighted blocks $\sqrt{w_k}\X_k$), to minimizing
\begin{equation}
	\sum_{k=1}^K\Vert \X_k - \U\Sigma_k \V_k^\intercal\Vert^2 \label{Crit}
\end{equation}
with $\U\in\Stiefel{N}{R}$, $\V_k\in\Stiefel{p_k}{R}$ for $k=1,\ldots,K$, which requires $R\leq\min_kp_k$. MCOA maximizes this criterion greedily, one dimension at a time, and its solution is in general suboptimal for \eqref{Crit}. The present study proposes an optimal alternative to MCOA.

\section{Optimal Multiple CO-inertia Analysis (OMCOA)}

OMCOA minimizes criterion \eqref{Crit} directly, over the $R$ dimensions simultaneously. Note that, in the canonical factorization \eqref{Eqn_Facto}, $\sum_{k=1}^K\Vert \X_k - \U\Sigma_k\V_k^\intercal\Vert^2=\Vert \X-\U\Sigma\textbf{P}^\intercal\Vert^2$, and that, with orthonormal block-loadings matrices $\V_1,\ldots,\V_K$, the solution of this problem is unique.

Solution of problem \eqref{Crit}  is prodived by an OLS algorithm based on the following lemmas.

\begin{lemma}
	For given matrices $\textbf{X}\in\mathcal M_{N,P}(\mathbb R),\textbf{H}\in\mathcal M_{P,R}(\mathbb R)$, the maximum of $\trace(\textbf{U}^\intercal\textbf{X}\textbf{H})$ with the constraint $\textbf{U}^\intercal.\textbf{U}=I_R$ is $\textbf{U}=\textbf{A}.\textbf{B}^\intercal$ where  $\textbf{X}.\textbf{H}=\textbf{A}.\Lambda.\textbf{B}^\intercal$, from the svd of $\textbf{X}.\textbf{H}$ \citep{cliff66}.
\end{lemma}





\noindent Consider $\textbf{H}_k=\Sigma_k.\textbf{V}^\intercal_k\in \mathcal M_{R,p_k}(\mathbb R)$ and $\textbf{H}=[\textbf{H}_1|\ldots|\textbf{H}_K]\in \mathcal M_{R,P}(\mathbb R)$. The iterative algorithm for building the solution of (1) requires to update successively $\textbf{U},\textbf{V}_k,\Sigma_k$ as follows:
\begin{enumerate}
	\item \underline{Updating of $\textbf{U}$:} \\  For given $\textbf{X}\in \mathcal M_{N,P}(\mathbb R)$, $\textbf{H}\in \mathcal M_{R,P}(\mathbb R)$, the minimum of $\Vert \textbf{X}-\textbf{U}.\textbf{H}\Vert^2$ with the constraint $\textbf{U}^\intercal.\textbf{U}=I_R$ is reached at the maximum of $\trace(\textbf{U}^\intercal.\textbf{X}.\textbf{H}^\intercal)$, since $\Vert\textbf{U}.\textbf{H}\Vert^2=\Vert\textbf{H}\Vert^2$. By lemma 1 (applied to $\textbf{H}^\intercal\in\mathcal M_{P,R}(\mathbb R)$), the solution is $\textbf{U}=\textbf{A}.\textbf{B}^\intercal$ where $\textbf{A},\textbf{B}$ are respectively the matrices of the left and right singular vectors from the svd of $\textbf{X}.\textbf{H}^\intercal$.
	\item \underline{Updating of $\textbf{V}_k$:} \\ For given $\textbf{X}_k\in \mathcal M_{N,p_k}(\mathbb R)$, $\textbf{U}\in \mathcal M_{N,R}(\mathbb R)$ orthogonal, $\Sigma_k\in \mathcal M_{R,R}(\mathbb R)$, the minimum of $\Vert \textbf{X}_k-\textbf{U}.\Sigma_k.\textbf{V}_k^\intercal\Vert^2$ with the constraint $\textbf{V}_k^\intercal.\textbf{V}_k=I_R$ is reached at the maximum of $\trace(\textbf{V}_k^\intercal.\textbf{X}_k^\intercal.\textbf{U}.\Sigma_k)$, since $\Vert\textbf{U}.\Sigma_k.\textbf{V}_k^\intercal\Vert^2=\Vert\Sigma_k\Vert^2$. By lemma 1 (applied to $\textbf{X}_k^\intercal$ and $\textbf{U}.\Sigma_k\in\mathcal M_{N,R}(\mathbb R)$), the solution is $\textbf{V}_k=\textbf{A}.\textbf{B}^\intercal$ where $\textbf{A},\textbf{B}$ are respectively the matrices of the left and right singular vectors from the svd of $\textbf{X}^\intercal_k.\textbf{U}.\Sigma_k$.
	 \item \underline{Updating of $\Sigma_k$:} \\ For given $\textbf{X}_k\in \mathcal M_{N,p_k}(\mathbb R)$, $\textbf{U}\in \mathcal M_{N,R}(\mathbb R)$ orthogonal, $\textbf{V}_k\in \mathcal M_{p_k,R}(\mathbb R)$ orthogonal, $\Sigma_k$ is given by 
	 \[\Sigma_k=\diag(\textbf{U}^\intercal.\textbf{X}_k.\textbf{V}_k).\] 
\end{enumerate}
These updates, $\textbf{U}\in \mathcal M_{N,R}(\mathbb R),\textbf{V}_k\in \mathcal M_{p_k,R}(\mathbb R)$, can be proven to guarantee that the criterion defined in  \eqref{Crit} is decreasing and ensure the monotonic convergence of the algorithm. 

\section{Comparison of MCOA and OMCOA}
\subsection{Simulation study}\label{sec_simu}
MCOA and OMCOA are compared on simulated data. Three blocks $\X_1,\X_2,\X_3$ with respectively $p_1=10$, $p_2=5$, $p_3=15$ variables measured on $N=100$ observations are generated from
\[\X_k=\textbf{U}\,\Sigma_k(t)\,\textbf{V}_k^\intercal+\textbf{E}_k, \quad \text{ for } k=1,2,3,\]
where the common structure $\textbf{U}$ has $R=3$ orthonormal components, the block-loadings $\textbf{V}_k$ are orthonormal and the residual term $\textbf{E}_k$ is such that $\Vert \textbf{E}_k\Vert^2=10\%\,\Vert \X_k\Vert^2$. The diagonal matrices $\Sigma_k(t)$ move linearly from a common profile to permuted profiles:
\[\Sigma_k(t)=(1-t)\,\Sigma^{(0)}_k+t\,\Sigma_k^{(1)}, \quad t\in[0,1],\]
with
\begin{itemize}
	\item $t=0$ (common profile): $\Sigma^{(0)}_1=\Sigma^{(0)}_2=\Sigma^{(0)}_3=\diag(0.7,0.5,0.3)$;
	\item $t=1$ (permuted profiles): $\Sigma^{(1)}_1=\diag(0.7,0.5,0.3)$, $\Sigma^{(1)}_2=\diag(0.5,0.3,0.7)$, $\Sigma^{(1)}_3=\diag(0.3,0.7,0.5)$, so that each block has its own dominant dimension of the common space $\textbf{U}$.
\end{itemize}
For $t=0$ and $t=1$, every block has the same total saturation $\sum_{r}(\sigma_k^{(r)})^2=0.83$. The singular values of the noise-free concatenated matrix $\X$ are $\bigl(\sum_k(\sigma_k^{(r)}(t))^2\bigr)^{1/2}$: they are well separated for $t=0$ and all equal to $\sqrt{0.83}$ for $t=1$, since $\sum_k\Sigma_k^{(1)\,2}=0.83\,\textbf{I}_3$. For each value $t\in\{0,0.1,\ldots,1\}$, $B=1000$ data sets were generated.

\subsection{Results}

\begin{figure}[!htb]
  \centering
  \begin{minipage}{.49\linewidth}
    \centering
    \includegraphics[width=\linewidth]{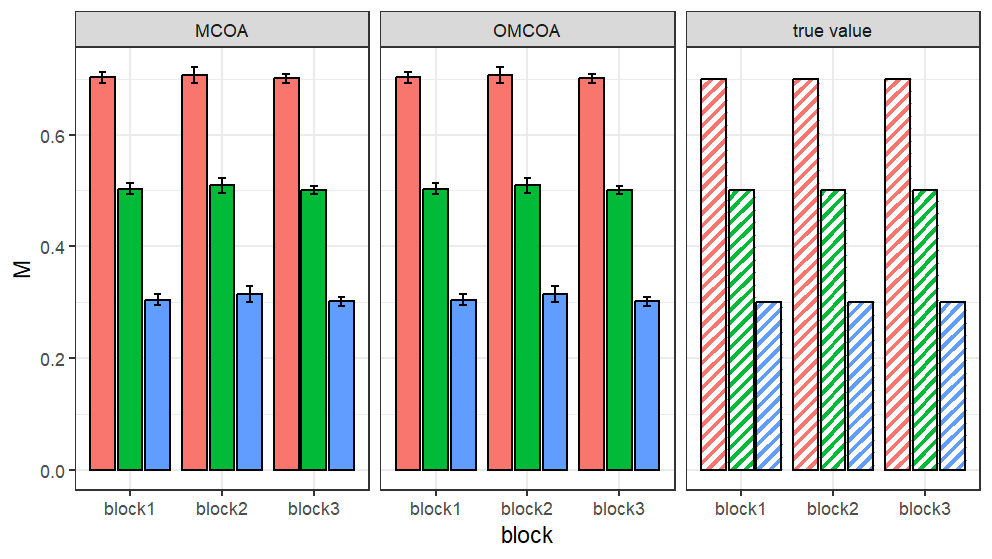}\\
    {\small (a) $t=0$ (common profile)}
  \end{minipage}\hfill
  \begin{minipage}{.49\linewidth}
    \centering
    \includegraphics[width=\linewidth]{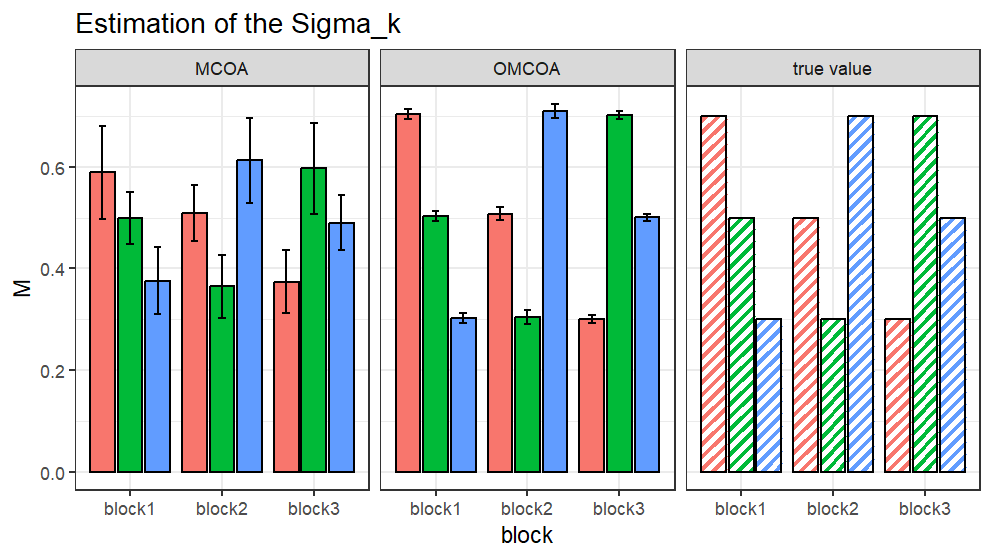}\\
    {\small (b) $t=1$ (permuted profiles)}
  \end{minipage}
  \caption{Estimation of $\Sigma_1,\Sigma_2,\Sigma_3$ by MCOA and OMCOA, and true values, for (a) $t=0$ and (b) $t=1$: median and 10\%--90\% quantiles of $\hat\sigma^{(r)}_k$ over the $B=1000$ replications (red: dimension 1, green: dimension 2, blue: dimension 3). \label{fig_s1}}
\end{figure}

Figure \ref{fig_s1} gives the estimates of $\Sigma_1,\Sigma_2,\Sigma_3$ obtained by MCOA and OMCOA for the two extreme configurations. For the common profile ($t=0$), both methods give the same estimates, without bias and with a very small variance. For the permuted profiles ($t=1$), OMCOA still recovers the three block profiles, whereas MCOA flattens them and yields highly variable estimates. The same pattern holds for the percentage of explained variance: for $t=1$, the median is about $83\%$ for MCOA against about $91.5\%$ for OMCOA (the noise-free part accounts for $90\%$ of the variance, the small excess for OMCOA comes from fitting part of the noise), while both methods give $91.5\%$ for $t=0$.

\begin{figure}[!htb]
  \centering
  \begin{minipage}{.48\linewidth}
    \centering
    \includegraphics[width=\linewidth]{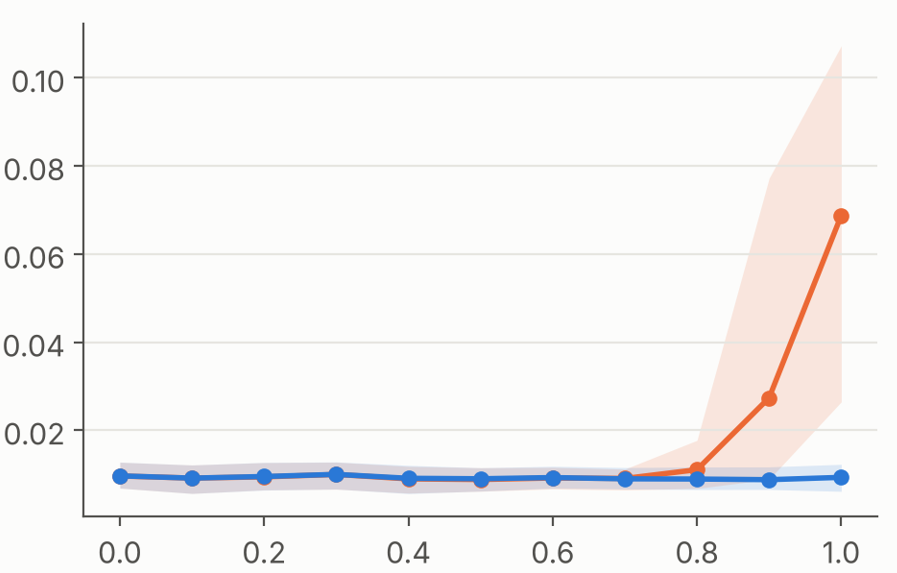}\\
    {\small (a) $MAE=\frac1{KR}\sum_{k,r} |\sigma^{(r)}_k(t)-\hat\sigma^{(r)}_k(t)|$}
  \end{minipage}\hfill
  \begin{minipage}{.48\linewidth}
    \centering
    \includegraphics[width=\linewidth]{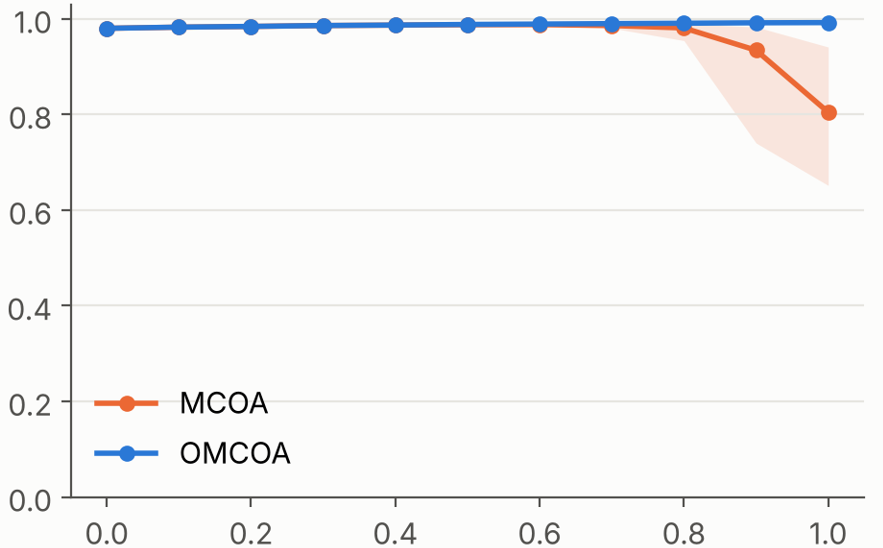}\\
    {\small (b) $\min_{r} |\cos(\textbf{u}^{(r)},\hat{\textbf{u}}^{(r)})|$}
  \end{minipage}
  \caption{Median and 10\%--90\% empirical quantiles, as a function of $t$ ($B=1000$ replications), of (a) the mean absolute error on the diagonal terms of $\Sigma_k$ and (b) the worst recovery of the common components (MCOA in orange, OMCOA in blue). \label{fig_s2}}
\end{figure}

Figure \ref{fig_s2} shows how the estimation deteriorates along the path. MCOA and OMCOA coincide as long as the singular values of $\X$ are well separated; MCOA breaks down when they get close ($t\geq 0.8$), both for the estimation of $\Sigma_k$ and for the recovery of the common components. This is explained by the sequential construction of MCOA: its first step is the SVD of $\X$, so when the singular values are (nearly) equal, $\textbf{u}^{(1)}$ is an arbitrary direction of $\mathrm{span}(\textbf{U})$ driven by the noise, and this error propagates through the deflation. OMCOA fits all the blocks simultaneously, so the block-specific profiles identify $\textbf{U}$.


\bibliographystyle{apalike}
\bibliography{Biblio}


\end{document}